\documentclass{amsart} 

\usepackage{a4wide}

\usepackage{amsmath, amsfonts,amssymb,amsthm,amscd,latexsym,cite,comment}
\usepackage{array}
\usepackage{mathrsfs}
\usepackage{color}
 \usepackage{lmodern}
\newtheorem{thm}{Theorem}[section]
\newtheorem{theorem}[thm]{Theorem}

\newtheorem{lemma}[thm]{Lemma}

\newtheorem{corollary}[thm]{Corollary}
\newtheorem{proposition}[thm]{Proposition}
\newtheorem{prop}[thm]{Proposition}

\newtheorem{remark}[thm]{Remark}

\newtheorem{question}{Question}
\newtheorem{example}[thm]{Example}
\newtheorem*{theorem*}{Theorem}
\newcommand{\cA}{{\mathcal A}}
\newcommand{\cB}{{\mathcal B}}
\newcommand{\cC}{{\mathcal C}}
\newcommand{\cD}{{\mathcal D}}

\newcommand{\cI}{{\mathcal I}}

\newcommand{\cM}{{\mathcal M}}

\newcommand{\cU}{{\mathcal U}}

\newcommand{\cZ}{{\mathcal Z}}

 \usepackage{color}
 \newcommand{\norm}[1]{\left\lVert#1\right\rVert}
\usepackage{hyperref}                   
\hypersetup{colorlinks,
    linkcolor=blue,%
    citecolor=blue}

\usepackage{caption}
 \usepackage{float}
\usepackage{tikz}
\usetikzlibrary{intersections}
\begin{document}

 \title[The ball-covering property]{The ball-covering property and open projections  of $C^*$-algebras}

\author[J. Huang]{Jinghao Huang}
\address{Institute for Advanced Study in Mathematics, HIT, Harbin, 150001, China}
\email{jinghao.huang@hit.edu.cn}

\author[K. Kudaybergenov]{Karimbergen Kudaybergenov}
\address{Institute for Advanced Study in Mathematics, HIT, Harbin, 150001, China and
Suzhou Research Institute of HIT, Suzhou, 215104, China}
\email{kudaybergenovkk@gmail.com}

\author[J. Lu]{Jimeng Lu}
\address{School of Mathematics and Statistics, University of New South Wales,
Kensington, 2052, Australia}
\email{jimeng.lu@unsw.edu.au}
 
 \thanks{J. Huang and K. kudaybergenov were supported the NNSF of China (No.12031004, 12301160 and 12471134) and by Basic Research Program of Jiangsu (BK20251783). 
 J. Lu was supported by the scholarship for  international students at UNSW}



\begin{abstract}
We present criteria for  the ball-covering property  (BCP) of $C^*$-algebras $\cA$.
Precisely, we show that the followings are equivalent:
  (1)  $\cA$ has the BCP;  
  (2) there exists a separable $C^*$-subalgebra $\cB$ in $\cA$
such that any non-trivial closed left ideal in $\cA$ has a non-zero intersection  with~$\cB$; (3)
the set $P(\cA)$ of all pure states  of  $\cA$ has a countable $\pi$-base.
This answers an question posed in \cite{HKL2023}.
As an application, it is shown that for
   a $C^\ast$-algebra  on a Hilbert
space $H$ which has  non-zero intersection with the  ideal  $K(H)$ of all compact operators on $H$, it  has
the BCP if and only if $H$ is separable.
It is also   shown that the BCP characterizes Kaplansky--Rickart algebras among AW$^*$-algebras without summand of type II$_1$.
\end{abstract}

\maketitle

\section{Introduction}

A normed  space $X$ is said to have the {\it ball-covering property} (BCP, for short) if its unit sphere can be covered by the union of countably many open/closed balls which do not contain  the origin~\cite{Cheng}.{\
The centers of the balls are called the {\it BCP points} of~$X$.
It is worth noting that the sequence of BCP points is not necessarily bounded.
Suppose that $\{B_n\}_{n\ge 1}$ is a sequence of balls off the origin whose union covers the unit sphere of $X$.
The space $X$ is said to have the {\it strong ball-covering property} (SBCP)~\cite{LZ2021}, if the radii of $\{B_n\}_{n\ge 1}$ is a bounded sequence. The space $X$ is said to have the {\it uniform ball-covering property} (UBCP) if $X$ has the SBCP, and there exists an open ball $B_0$ containing the origin such that $B_n \cap B_0 =\emptyset $ for all $n\in \mathbb{N}$.

It is clear that separable Banach spaces have the BCP. In \cite{FZ}, Fonf and Zanco proved that the dual $X^*$ of a Banach space $X$ is weak$^*$-separable if and only if there is a new norm on $X$ which is $(1+\epsilon)$-equivalent to the original norm and has the BCP.
The space $\ell_\infty$ is a typical example of a  nonseparable space having the BCP~\cite{Cheng}.
Even though $\ell_\infty$ is isomorphic to $L_\infty (0,1)$, Luo and Zheng showed that $L_\infty(0,1)$ fails the BCP~\cite{LZ2020}.
In \cite{LLLZ}, the authors gave a topological
characterization of the BCP of the continuous function space $C_0(K)$. Namely, the continuous function space
$C_0(K)$ has the BCP/UBCP if and only if $K$ has a countable
$\pi$-base.
A noncommutative version of the above result was also established in \cite{LLLZ}, that is,
   $B(c_0),$ $B(\ell_p)$, $1\le p<\infty$,
  have the BCP.
  Recently, in a joint paper of the first two authors, it is   shown
that a von Neumann algebra has the BCP/UBCP if and only if it is atomic and can be represented on a separable Hilbert space  \cite[Theorem~3.8]{HKL2023}.
Criteria for the BCP of noncommutative symmetric spaces were also given in \cite{HKL2023}.
It is a natural question to ask the following question.
\begin{question}\label{q1}\cite[Question 3]{HKL2023}
How to
characterize  those  $C^\ast$-algebras $\cA$ having  BCP/UBCP.
\end{question}

In \cite{Akemann69, Akemann70},
Akemann introduced and studied  important notions of open and closed projections in $C^*$-algebras, which are  non-commutative generalization of the notions open and closed subsets in topological space.
In particular, these notions allowed to obtain several versions of non-commutative Stone-Weierstrass theorem for a general $C^*$-algebras
\cite[Theorems~3, 7, 9, 10]{Akemann69}.
One of the important properties of these notions is 
one-to-one correspondences between open projections,
hereditary subalgebras and closed left  ideals of a $C^*$-algebra \cite{Pedersen2018}.
For literatures concerning open projections and its applications, we refer to 
 \cite{KSch2023, NgW2012, ORT2011, PZ98, Pfitzner} and references therein.

Let $\cA$ be a unital commutative $C^\ast$-algebra and let $P(\cA)$ be the  space of all pure states of $\cA.$
The pure state space  $P(\cA)$ is a compact Hausdorff space with respect to
  the
weak$^\ast$-topology,    and,  by the  well-known Gelfand--Naimark Theorem \cite[Theorem 4.4.3]{KR} (see also \cite[Theorem II.2.2.4]{Blackadar}),
the $C^\ast$-algebra $\cA$ is *-isomorphic to the $C^\ast$-algebra $C(P(\cA))$
of all complex-valued continuous functions on $P(\cA).$

Let $K$ be a topological space. A collection of non-empty open subsets
$\mathcal{U} = \left\{U_\alpha\right\}_{\alpha\in  A}$ of $K$ is called a $\pi$-base (weak base) for $K$
if every non-empty open subset
of $K$ contains some $U_\alpha$ in $\mathcal{U}$ \cite[Page 15]{T}.
 In the setting of commutative $C^*$-algebras,  \cite[Theorem 2.1]{LLLZ} can be reformulated as follows:
\begin{theorem*}
For  a  unital commutative $C^\ast$-algebra $\cA$, the followings are equivalent:
\begin{enumerate}
\item $\cA$  has the BCP/UBCP;
\item the pure state space $P(\cA)$  has a countable $\pi$-base.
\end{enumerate}
\end{theorem*}
In particular, there exist   non-separable commutative $C^*$-algebras containing no minimal projections,
but  having the BCP. Namely, if $K$ is a non-metrizable compact set having a countable $\pi$-base and without any isolated points, then
$C(K)$ is a non-separable $C^*$-algebra  without minimal projections and having BCP.
It should be noted that in \cite{Wright1976-1},  Wright introduced the notion of a hyperseparable topological space in order to describe certain classes of Kaplansky–Rickart algebras. This  coincides with the notion of  topological spaces that possess a countable $\pi$-base.

In  Theorem~\ref{main-thm} below,  we show that a $C^*$-algebra $\cA$ has the BCP/UBCP if and only if there exists a separable $C^*$-subalgebra $\cB$ in $\cA$ such that any non-trivial closed left ideal in $\cA$ has a non-zero intersection  with $\cB$, which answers Question~\ref{q1}. 
The main ingredient of the proof is an one-to-one correspondence between open projections and closed left ideals of $C^*$-algebras.

It is well-known \cite[Proposition 3.24]{FHHSPZ} that the unit ball $X^*_1$ of the dual space $X^*$ of a Banach space $X$ is weak$^*$-metrizable if and only if $X$ is norm-separable. Since $X_1^*$ is a weak*-compact set, its metrizability is equivalent to the existence of   a countable open base
\cite[Theorem 4.18 and Corollary 4.16]{Engelking}. In other words, $X$ is norm-separable if and only if  $X^*_1$ has a countable open base
in the weak$^*$ topology. Also,
note that
the BCP implies the $w^*$-separability of the dual space~\cite{Cheng}. By the  Krein--Milman Theorem,
$X^*_1$ is the closed convex hull of the extremal boundary $\partial X^*_1$ of $X^*_1.$ The class of topological spaces having countable $\pi$-base is  intermediate   between the classes having countable base and separable (see graph below).
\begin{center}

\scalebox{0.7}{ 
\begin{tikzpicture}

\begin{scope}[shift={(3cm,-5cm)}, fill opacity=0.5,
  mytext/.style={text opacity=1,font=\large\bfseries}]

\draw[fill=green, draw = red] (0,0) circle (2);
\draw[fill=blue, draw = blue, name path=circle 1] (0,0) circle (1.2);

\draw[fill=green] (6,0) circle (2);
\draw[fill=yellow] (6,0) circle (2.8);
\draw[fill=blue, name path=circle 1] (6,0) circle (1.2);

\node[mytext] at (0, 3.3) (A) {\tiny a Banach space $X$};
\node[mytext] at (6, 3.3) (A) {\tiny the unit ball of the dual space $X^*$ };
  \node[mytext] at (6, 3) (A) {\tiny
 endowed with the $w^*$-topology};

\node[mytext] at (0,1.5) (A) {\tiny the BCP};
\node[mytext] at (0,0) (B) {\tiny norm separability};
\node[mytext] at (6, 2.5) (C) {\tiny  $w^*$-separability };
\node[mytext] at (6, 1.5) (D) {\tiny countable $\pi$-base};
\node[mytext] at (6,0) (E) {\tiny countable base};

\draw [->] (A) -- (C);
\draw [<->] (B) -- (E);
\draw [<->] (A) -- (D);

\node[mytext] at (2.5, 2.1)   {\tiny yes};
\node[mytext] at (2.5, 1.3)   {\tiny unknown};
\node[mytext] at (2.5, 0.2)   {\tiny yes};

\end{scope}
\end{tikzpicture}
}
\end{center} 
For  this reason,  the following  question arises naturally.

\begin{question}\label{Q2}
Let $X$ be a Banach space and let $\partial(X^*_1)$ be the extremal boundary of the unit ball of $X^*.$
Are the following assertions equivalent?

(a) $X$ has the BCP;

(b) $\partial(X^*_1)$ has a countable $\pi$-base.
\end{question}

Theorem~~\ref{main-thm} allows us to
answer Question \ref{Q2} in the affirmative
 in the case of $C^*$-algebras,
which is also a non-commutative generalization of \cite[Theorem 2.1]{LLLZ} (see  Theorem~\ref{bcptopcr}).

We also apply Theorem~\ref{main-thm} to   $C^\ast$-algebras $\cA$ acting irreducibly on a Hilbert
space $H$ and having non-zero intersection with the   ideal of compact operators  $K(H).$ In this case,  we show that $\cA$ has the BCP if and only if
$H$ is separable (see Proposition~\ref{k(h)}).
In the last section, we prove that an $AW^*$-algebra $\cA$ has the BCP/UBCP if and only if it is a Kaplansky--Rickart algebra,
that is, the regular $\sigma$-completion of a separable $C^*$-algebra (see Theorem~\ref{bcpaw} below).

\section{The BCP of $C^*$-algebras}

Below, we recall some facts concerning $C^*$-algebras
  (see  \cite{Blackadar, Dixmier1969, KR, Murphy, Pedersen2018} for details). Throughout this paper, our $C^*$-algebras
are not necessarily unital.

Let $\cA$ be a $C^*$-algebra and $\cA^{**}$ be its second
dual. Recall that the second dual $\cA^{**}$ of a $C^*$-algebra $\cA$
is canonically a von Neumann algebra, and we regard $\cA$ as a $C^*$-subalgebra of $\cA^{**}$ in the
canonical way. More precisely, let $H$ be the universal Hilbert space for $\cA$ and let $\pi$ be 
the universal representation. Recall that the enveloping von Neumann algebra $\cA''$ of $\cA$ is the
 closure of $\pi(\cA)$ in the strong operator topology in $B(H).$
The enveloping von Neumann algebra $\cA''$ of a $C^*$-algebra
$\cA$ is isomorphic, as a Banach space, to the second dual of $\cA^{**}$ (see \cite[Proposition 3.7.8]{Pedersen2018}).
Note that if $\cB$ is a $C^*$-subalgebra in $\cA,$ then the enveloping von Neumann algebra $\cB''\equiv \cB^{**}$ of $\cB$ can be regarded as a von Neumann subalgebra
in $\cA''\equiv \cA^{**}$ (see \cite[Corollary 3.7.9]{Pedersen2018}).

Recall that \cite{Akemann69, Akemann70} a projection $p \in  \cA^{\ast\ast}$ is said to be open if there exists
an increasing net $\{x_i\}_{i\in I}$ of positive elements in $\cA$ such that $x_i \uparrow p$ in
the weak$^\ast$-topology of $\cA^{\ast\ast}.$ A projection $q\in \cA^{**}$ is closed, if $\mathbf{1}-q$ is an open projection.

By Vigier theorem  \cite[Theorem 4.1.1]{Murphy},
we have that any  increasing
and bounded above net $\{x_i\}_{i\in I}$ in $\cA''$ is always converges in the strong operator topology.
So, if we work with  a bounded above net $\{x_i\}_{i\in I}$ in $\cA'',$
it suffices to require only that the given net is increasing.

It should be noted \cite[Proposition 3.11.9]{Pedersen2018} that the definition of open projection is  equivalent to the following:
a projection $p$  is open if it belongs to the strong operator closure of the hereditary $C^*$-subalgebra  $p\cA^{**}p\cap \cA$  of $\cA.$ Recall
that  a $C^*$-subalgebra $\cB$ of $\cA$ is hereditary, if $0\le a\le b$, $a\in \cA$ and $b\in \cB$ implies that $a\in \cB.$

Note that if $\{p_i\}_{i\in I}$ is a family of open projections in $\cA^{**},$ then the supremum
$p=\vee_{i\in I}p_i$ is also open \cite[Proposition II. 5]{Akemann69}.
However, 
in general, for two open projections $p$ and $q$ its infimum $p \wedge q$ is not necessarily open \cite[Example II. 6]{Akemann69}.

We note that by \cite[Proposition 3.1]{KSch2023} for any  $C^*$-algebra $\cA$,  the continuous part
(that is, the non-type I part) of $\cA^{**}$ does not admit a non-zero open projection.
Further, by \cite[Lemma 2.3]{KSch2023}, if a non-zero projection $p\in \cA^{**}$
is minimal and open, then $p\in \cA.$

Let $x\in \cA$ be a self-adjoint element. All projections of the form  $e_{(\alpha, \beta)}(x)$ is open in $\cA^{**},$
where $e_{(\alpha, \beta)}(x)$ is the spectral projection of $x$ in $\cA^{**},$ corresponding to the interval $(\alpha, \beta)$ (see \cite[Theorem 2.2]{APT73}, \cite[Page 356]{Pfitzner}).

Denote by $s(x)$ the support of $x$ in $\cA^{**}$. Since
$$
\left(\frac{x}{\|x\|_\infty}\right)^{\frac{1}{n}}\uparrow s(x),
$$
it follows that the support projection $s(x)$  of any positive element $x$ is an
open projection in $\cA^{**}$.
We shall frequently use the above properties in the current section.

The main result of the present paper  is the following, which answers Question \ref{q1} in terms of closed left ideals of a $C^*$-algebra.

\begin{theorem}\label{main-thm}
Let $\cA$ be a   $C^\ast$-algebra. The following statements are equivalent:
\begin{enumerate}
\item[(a)] $\cA$ has the BCP/UBCP;
\item[(b)] $\cA_{sa}$  has the BCP/UBCP;
\item[(c)] there exists a separable $C^*$-subalgebra $\cB$ in $\cA$ such that
any non-zero norm closed  left ideal of $\cA$ has a non-zero intersection  with~$\cB.$
\end{enumerate}
\end{theorem}

Note that  condition (c) above is equivalent to any of the followings.
\begin{enumerate}
\item[(d)] {\it there exists a separable $C^*$-subalgebra $\cB$ in $\cA$ such that any non-zero hereditary $C^*$-subalgebra of $\cA$ has a non-zero intersection  with~$\cB.$}
\item[(e)] {\it there exists a separable $C^*$-subalgebra $\cB$ in $\cA$ such that any non-zero open projection in $\cA^{**}$ contains a non-zero open subprojection from $\cB^{**}.$}
\end{enumerate}
These equivalences immediately follow from the following well-known one-to-one correspondences between open projections,
hereditary subalgebras, and closed left  ideals of a $C^*$-algebra.
The assignments
\begin{center}
$p\rightarrow \cA^{**} p \cap \cA$ and $p\rightarrow p\cA^{**}p \cap \cA$
\end{center}
establish bijective correspondences between the classes of open projections in $\cA^{**},$
norm-closed left ideals in $\cA,$ and closed, hereditary $C^*$-subalgebras of $\cA$ (see
\cite[3.10.7, 3.11.10]{Pedersen2018} and \cite[Theorem 1.1]{Pedersen1968}).

(c)~$\Longrightarrow$~(d). Any hereditary $C^*$-subalgebra in $\cA$ has the form $p \cA^{**} p \cap \cA,$
where  $p$ is a non-zero open projection in $\cA^{**}.$
Take a non-zero element $x$ from the intersection of the closed left ideal
$x\in \cA^{**} p\cap \cA$ and $\cB.$ Then $x^* x \in p \cA^{**} p \cap \cB.$

(d)~$\Longrightarrow$~(e). Assume that $p \cA^{**} p\cap \cB$
is non-zero for an open projection $p$ in $\cA^{**}.$ Take a non-zero positive element $x\in p \cA^{**} p\cap \cB.$
Then, 
$\displaystyle
\left(\frac{x}{\|x\|_\infty}\right)^{\frac{1}{n}}\uparrow_n  s(x),
$
and $s(x)$ is an open projection in $\cB^{**}$ and it is a subprojection of $p.$

(e)~$\Longrightarrow$~(c). Let $p$ be a non-zero open projection in $\cA^{**}.$ Take a non-zero open projection $q$ in $\cB^{**}$ such that $q\le p.$ Then there exists a increasing net $\{x_i\}_{i\in I}$  such that
$0\le x_i \uparrow q,$ where $x_i \in \cB_+.$ Hence, there exists an index $i$ such that $x_i$ is non-zero and  $x_i \in q \cA^{**} q \cap \cB \subseteq p \cA^{**} p \cap \cB.$

Before proceeding to the proof of
  Theorem~\ref{main-thm}, we need several  Lemmas.

Let $\cA$ be a $C^*$-algebra and let $p$ be a non-zero open projection in $\cA^{**}.$ Assume that
$a,b\in \cA^{**}$ are self-adjoint elements such that
\begin{align*}
\alpha p\le a \le \beta p  ~\mbox{ and }~ 0 \le b \le \gamma p,
\end{align*}
where $\gamma \ge \beta >\alpha\ge 0.$ Then, we have 
\begin{align}\label{pqab}
\|a-b\|_\infty \le \max\left\{\gamma-\alpha, \beta\right\}.
\end{align}
Indeed, since
\begin{align*}
\alpha p\le a \le  \beta p,\,\, -\gamma p\le -b \le 0,
\end{align*}
it follows that
\begin{align*}
-(\gamma-\alpha) p \le a-b \le  \beta p.
\end{align*}
Hence,
\begin{align*}
\|a-b\|_\infty \le \max\left\{\gamma-\alpha, \beta\right\}.
\end{align*}

The following lemma provides a criterion for a $C^*$-algebra to have the BCP.

\begin{lemma}\label{bcpforsa}
Let $\cA$ be a $C^*$-algebra and let $\cB$ be a separable $C^*$-subalgebra in $\cA$ satisfying Condition (c) of Theorem~\ref{main-thm}. Assume that
$0<\varepsilon<\mu.$ Then for any
element $x$ in the sphere of radii $\mu$ of $\cA_{sa}$ there exists an element $y\in \cB_{sa}$ such that
\begin{align*}
\|x-y\|_\infty & \le \mu
\end{align*}
and
\begin{align}
\label{y2mu}
\|y\|_\infty & =2\mu-\varepsilon.
\end{align}
In particular, $\cA_{sa}$ has the UBCP.
\end{lemma}

\begin{proof} Let $0<\varepsilon<\mu$ and $x\in \cA_{sa}$ be such that $\|x\|_\infty=\mu.$
Consider a decomposition
$x=x^+-x^-,$
where $x^+$ and $x^-$ are positive and negative parts of $x.$ Note that $x^+x^-=0,$ and hence,
$s(x^+)s(x^-)=0.$ Since
$$
\|x\|_\infty=\max\{\|x^+\|_\infty, \|x^-\|_\infty\}=\mu,
$$
we may assume that $\|x\|_\infty=\|x^+\|_\infty=\mu,$ otherwise consider the element $-x$ instead of $x$.
Then $p=e_{(\mu-\varepsilon, \mu]}(x^+)$ is a non-zero open projection in $\cA^{**}$ (see \cite[Theorem 2.2]{APT73}).
It is clear that
\begin{align}\label{sup}
p\le s(x^+).
\end{align}
By the condition (d) of Theorem~\ref{main-thm}, there exists an element
$z\in \cB_{sa}$ with $\norm{z}_\infty =1$ and $0\le z\le p.$ Take a function
$f$ from $C[0,1]$ such that
$0\le f(t)\le 1$ for all $\displaystyle t\in \left[0, \frac{1}{2}\right]$ and $f(t)=1$ for all $\displaystyle t\in \left[\frac{1}{2},1\right]$ and let 
$\displaystyle \chi_{\left(\frac{1}{2}, 1\right]}$ be  the characteristic function of the interval $\displaystyle \left(\frac{1}{2}, 1\right].$ We have 
\begin{align}\label{fzp}
0\le f(z)\le p.
\end{align}
Moreover,
$q=\chi_{\left(\frac{1}{2}, 1\right]}(z)$ is a non-zero open projection in $\cB^{**}$ such that
$q\le p$ and
\begin{align}\label{qf(z)}
qf(z)=f(z)q=q,
\end{align}
because $f\chi_{\left(\frac{1}{2}, 1\right]}=\chi_{\left(\frac{1}{2}, 1\right]}.$
Setting
\begin{align*}
y=(2\mu-\varepsilon)f(z),
\end{align*}
by \eqref{qf(z)}, we have that
\begin{align}\label{qy2mu}
qy=yq=(2\mu-\varepsilon)q.
\end{align}
Since $\|f(z)\|_\infty=1,$ it follows that
$
\|y\|_\infty =2\mu-\varepsilon,
$
which shows that the element $y$ satisfies \eqref{y2mu}. By the construction of $y,$  we have that
\begin{align}\label{xnx+}
y\stackrel{\eqref{fzp}}{=}yp=py=pyp, \quad  x p\stackrel{\eqref{sup}}{=}x^+p= px^+p,
\end{align}
and therefore
\begin{align}\label{perptop}
y(\mathbf{1}-p)=yp(\mathbf{1}-p)=0.
\end{align}
Further, we obtain that
\begin{eqnarray*}
\left\| x-y \right \|_\infty & =& \left\|(x-y)p+ (x-y)(\mathbf{1}-p)\right\|_\infty\\
& \stackrel{\eqref{xnx+},\eqref{perptop}}{=}&
\|p (x^+ -y)p-(\mathbf{1}-p)x(\mathbf{1}-p)\|_\infty\\
&
=&\max\left\{\|p(x^+-y)p\|_\infty, \|(\mathbf{1}-p)x(\mathbf{1}-p)\|_\infty\right\}\\
&
\le& \max\left\{\|p(x^+-y)p\|_\infty, \|x\|_\infty\right\}\\
&
=& \max\{\|p(x^+-y)p\|_\infty, \mu\}.
\end{eqnarray*}
It remains to  estimate  $\|p(x^+-y)p\|_\infty.$  Taking into account
\begin{align*}
(\mu-\varepsilon)p \le px^+p \le \mu p
\end{align*}
and
\begin{align*}
0\le pyp \le (2\mu-\varepsilon)p,
\end{align*}
by \eqref{pqab}, we obtain that
\begin{align*}
\left\|p(x^+-y)p\right\|_\infty  & \le \max\{2\mu-\varepsilon -(\mu-\varepsilon), \mu\}=\mu.
\end{align*}
Hence,
\begin{align*}
\left\|x-y\right \|_\infty & =\max\{\left\|p(x^+-y)p \right \|_\infty, \mu\}=  \mu.
\end{align*}
The proof is completed.
\end{proof}

\begin{lemma}\label{bcpforA}
If  there is  a separable $C^*$-subalgebra $\cB$ in $\cA$ satisfying Condition (c) of Theorem \ref{main-thm}, then $\cA$ has the UBCP.
Moreover, any norm dense subset $\{y_n\}_{n\ge 1}$ in the ball  of radii $3$ of $\cB$ is a UBCP points for $\cA.$
\end{lemma}

\begin{proof} Let $x=a+ib\in \cA$ be a norm one element, where $a,b$ are self-adjoint. We may assume that
$\|a\|_\infty \ge \|b\|_\infty,$  otherwise we may consider the element $ix$ instead of $x$. 
Further, we will assume that $\|a\|_\infty=\|a^+\|_\infty=\mu.$ The case when
$\|a\|_\infty=\|a^-\|_\infty=\mu$ can be proved similarly.

By Lemma~\ref{bcpforsa},
there exists an element $0\le c\in \cB_{sa}$  such that
\begin{align}\label{pap}
\|a-c\|_\infty & \le \mu
\end{align}
and 
\begin{align}\label{2pap}
\|c\|_\infty & = 2\mu-\varepsilon.
\end{align}
Moreover, there exists a non-zero open projection $q\in \cB^{**}$ (see \eqref{qy2mu}) such that
\begin{align}\label{qyyq}
qc=cq=(2\mu-\varepsilon)q,
\end{align}
where $0<\varepsilon<\mu.$

We will consider the following two cases.

{\it Case 1: $\displaystyle \|b\|_\infty\le \frac{1}{3}.$} In this case, we take $\displaystyle 0<\varepsilon<\frac{1}{12}.$
Since
$$
1=\|a+ib\|_\infty \le \|a\|_\infty+\|b\|_\infty\le \|a\|_\infty+\frac{1}{3},
$$
it follows that
\begin{align}\label{mua}
\mu=\|a\|_\infty\ge \frac{2}{3}.
\end{align}
Further,
\begin{align}\label{pa-+p}
\|x-c\|_\infty & \le \|a+ib-c\|_\infty \le \|a-c\|_\infty+\|b\|_\infty \stackrel{\eqref{pap}}{\le} \mu+\frac{1}{3}.
\end{align}
Combining  \eqref{2pap} and \eqref{pa-+p},  we obtain that
\begin{align*}
\|c\|_\infty -\|x-c\|_\infty &\ge 2\mu-\varepsilon -\left(\mu+\frac{1}{3}\right)\\
& = \mu-\varepsilon-\frac{1}{3} \stackrel{\eqref{mua}}{\ge} \frac{2}{3}-\frac{1}{3}-\varepsilon=\frac{1}{3}-\varepsilon> \frac{1}{4}.
\end{align*}
 In this case, we set  $d=0$. 

{\it Case 2:} $\displaystyle \nu:=\|b\|_\infty>\frac{1}{3}.$
Set
\begin{align}\label{numu64}
\varepsilon & =\frac{\nu^2}{32\mu}.
\end{align}
There exist open projections $s_1$ and $s_{-1}$ in $\cB^{**}$ such that
\begin{align*}
s_1 \le s(b^+),\,\,\, s_{-1}\le s(b^-).
\end{align*}
There exist positive elements $h_1$ and $h_{-1}$ in $\cB$ with the unit norms such that $s(h_{\pm1})\le s_{\pm1}.$
Note that $h=h_1-h_{-1}\neq 0,$ because at least one of  $b^+ $ and $b^-$ is non-zero.

Set
\begin{align*}
e_1 & :=e_{(0,1]}(h),\\
e_\delta & := e_{(-\delta, \delta)}(h),\\
e_{-1} &: = e_{[-1,0)}(h),
\end{align*}
where $\delta$ is a positive number such that $\displaystyle \nu-\delta>\frac{1}{3}.$
Note that $e_1,$ $e_\delta$ and $e_{-1}$ are open projections.
Recall that $q$ is an open projection satisfying \eqref{qyyq}.
Since
\begin{align*}
qe_1q+qe_\delta q+qe_{-1}q & = q\left(e_1+e_\delta +e_{-1}\right)q\ge q\mathbf{1}_{\cB^{**}}q=q,
\end{align*}
it follows that there exists $j \in \{-1, \delta, 1\}$ such that
\begin{align*}
\|qe_jq\|_\infty & \ge \frac{1}{3}.
\end{align*}

Let us first consider the case when $\displaystyle \|q e_1 q\|_\infty \ge \frac{1}{3}.$

Since $h_1^{\frac{1}{n}}\uparrow_n  e_1,$ it follows that
$qh_1^{\frac{1}{n}}q\uparrow qe_1q$ as $n\rightarrow \infty.$ 
Therefore, 
\begin{align*}
\|q h_1^{\frac{1}{n}} q\|_\infty \rightarrow \|q e_1q\|_\infty.
\end{align*}
Hence, there exists a number $m$ such that
\begin{align}\label{qh+q}
\|q h_1^{\frac{2}{m}} q\|_\infty \ge \frac{1}{4}.
\end{align}
Set
\begin{align}\label{dh+m}
d & = \nu h_1^{\frac{1}{m}}.
\end{align}
Since
\begin{align}\label{sbd}
0\le b^+   \le \nu s(b^+) \mbox{ and } 0\le d \le \nu s(b^+),
\end{align}
it follows from  \eqref{pqab}   that
\begin{align}\label{sbdnu}
\|s(b^+)(b^+-d)s(b^+)\|_\infty  &  \le \nu.
\end{align}
Moreover, since $\nu=\|b\|_\infty,$ it follows that 
\begin{eqnarray*}
\|b-d\|_\infty  &  =&  \|b^+-b^- -d\|_\infty\\
& \stackrel{\eqref{sbd}}{=}&\|s(b^+)(b^+ -d)s(b^+)-(\mathbf{1}_{\cB^{**}}-s(b^+))b^-(\mathbf{1}_{\cB^{**}}-s(b^+))\|_\infty\\
& =&
\max\left\{\|s(b^+)(b^+ -d)s(b^+)\|_\infty, \|(\mathbf{1}_{\cB^{**}}-s(b^+))b^-(\mathbf{1}_{\cB^{**}}-s(b^+))\|_\infty\right\}\\
& \le& \max\left\{\|s(b^+)(b^+-d)s(b^+)\|_\infty, \|b\|_\infty\right\}  \stackrel{\eqref{sbdnu}}{=} \nu. 
\end{eqnarray*}

Let us show that  $y=c+id$  is a required element.

Since  $\mu, \nu \le 1,$ it follows that
\begin{align}\label{y3}
\|y\|_\infty &  \le  \|c\|_\infty+\|d\|_\infty \le 2\mu-\varepsilon+\nu<3.
\end{align}
Further,
\begin{align}\label{normx-y}
\|x-y\|_\infty &  \le  \|a-c\|_\infty+\|b-d\|_\infty \le \mu+\nu.
\end{align}
By construction, we have the following relations:
\begin{align*}
qc^2q &  \stackrel{\eqref{qyyq}}{=} (2\mu -\varepsilon)^2q
\end{align*}
and
\begin{align*}
\|qd^2q\|_\infty & = \|q\nu^2 h_1^{\frac{2}{m}}q\|_\infty =\nu^2 \|q h_1^{\frac{2}{m}}q\|_\infty
\stackrel{\eqref{qh+q}}{\ge}  \frac{\nu^2}{4}.
\end{align*}
By \eqref{qyyq}, we obtain that
\begin{align*}
q(cd-dc)q & = qcdq-qdcq=(2\mu-\varepsilon)(pdp-pdp)=0.
\end{align*}
The above inequality together with  following inequality
\begin{align*}
y^* y & = (c+id)^*(c+id)= c^2+d^2+i(cd-dc)
\end{align*}
implies that 
\begin{align*}
\left\|qy^* yq\right\|_\infty =\norm{q(c^2+d^2) q}_\infty   = \left\|
(2\mu-\varepsilon)^2q+qd^2q\right\|_\infty \ge (2\mu-\varepsilon)^2+\frac{\nu^2}{4}.
\end{align*}
Thus, 
\begin{align*}
\|y^* y\|_\infty & =\|q\|_\infty \|y^*y\|_\infty \|q\|_\infty \ge \|q y^* yq\|_\infty \ge (2\mu-\varepsilon)^2+\frac{\nu^2}{4},
\end{align*}
and, hence
\begin{align}\label{norm3bcp}
\sqrt{(2\mu-\varepsilon)^2+\frac{\nu^2}{4}} & \le \|y\|_\infty \stackrel{\eqref{y3}}{<}3.
\end{align}

Let us estimate $\|y\|_\infty -\|x-y\|_\infty.$

By \eqref{numu64}, we obtain that
\begin{align}\label{muepsilon}
-4\mu\varepsilon +\frac{\nu^2}{4} & = 4\mu\varepsilon.
\end{align}
Therefore, noting that $\mu\ge \nu$,  we have 
\begin{align*}
\|y\|_\infty -\|x-y\|_\infty &\stackrel{\eqref{normx-y}}{\ge} \sqrt{(2\mu-\varepsilon)^2+\frac{\nu^2}{4}}-(\mu+\nu)\\
& = \sqrt{4\mu^2-4\mu \varepsilon +\frac{\nu^2}{4}+\varepsilon^2}-(\mu+\nu)\\
& \stackrel{\eqref{muepsilon}}{=} \sqrt{(2\mu+\varepsilon)^2}-(\mu+\nu)=\varepsilon +(\mu-\nu)\ge \varepsilon.
\end{align*}
Since
\begin{align*}
\nu > \frac{1}{3} \mbox{ and } \mu\le 1,
\end{align*}
it follows that 
\begin{align*}
\varepsilon & =\frac{\nu^2}{32\mu}> \frac{1}{298},
\end{align*}
which completes the proof in the case when $\displaystyle \|qe_1q\|_\infty \ge \frac{1}{3}.$

The left two cases can also be derived using similar arguments. Indeed, in the case when
\begin{align*}
\|qe_{-1}q\|_\infty & \ge \frac{1}{3},
\end{align*}
we need to replace $h_1$ to $h_{-1}$ and $d=\nu h_1^{\frac{1}{2m}}$ to $d=-\nu h_{-1}^{\frac{1}{2m}}$ in \eqref{dh+m}.

In the case when
\begin{align*}
\|qe_\delta q\|_\infty & \ge \frac{1}{3},
\end{align*}
we may take  a norm one positive element $h_\delta\in \cB_{sa}$ with $h_\delta  \le e_\delta,$
and replace the projections $e_1$   with $e_\delta$, 
and set $\displaystyle d=\left(\nu-\delta\right)h_\delta^{\frac{1}{m}}$ and $\displaystyle \varepsilon=\frac{(\nu-\delta)^2}{32\mu}$ in the  above argument.
We can construct the required element  $y=c+id.$

Let $\{y_n\}_{n\ge 1}$ be an arbitrary norm dense subset in the ball  of radii $3$ of $\cB.$
As we have  shown in \eqref{norm3bcp} for any $x\in \cA$ with the norm one there exists an element $y\in \cB$ with $\|y\|_\infty<3$ such that
$$
\displaystyle \|x-y\|_\infty< \|y\|_\infty-\epsilon,
$$
where $\epsilon=\frac{1}{298}.$
Take an element $y_n$ such that $\displaystyle \|y-y_n\|_\infty <\frac{\epsilon}{3}.$ Then
 $\displaystyle \|y_n\|_\infty >\|y\|_\infty -\frac{\epsilon}{3}.$
We have that
\begin{align*}
\|x-y_n\|_\infty & \le \|x-y\|_\infty +\|y-y_n\|_\infty <\|y\|_\infty -\epsilon +\frac{\epsilon}{3}< \|y_n\|_\infty-\frac{\epsilon}{3}.
\end{align*}
The proof is completed.
\end{proof}

Recall that an order ideal in a partially
ordered Banach space $X$ (for our purpose,  $X$ is $\cA^*$) is
a subset $\cI$ of the positive
cone satisfying:
$x, y \in  \cI\Rightarrow  x + y \in  \cI;$ $x\in \cI$
and $\lambda\ge 0$ a scalar $\Rightarrow  \lambda x\in \cI;$
$0\le x\le y\in I\Rightarrow x\in \cI.$

The support of a positive functional
$\phi\in \cA^*$ is the smallest projection $e$  in $\cA^{**}$ such that
$\phi(e)=\|\phi\|.$ The support of an order ideal $E$ in $\cA^*$ is the supremum
of the supports of the elements of $E$ in $\cA^{**}.$

It is known that for any $\phi\in \cA^*$, there exists a unique weakly continuous linear functional $\phi'$ on
$\cA^{**}$  such that $\phi'|_\cA=\phi$ \cite[Corollary 12.1.3 (ii)]{Dixmier1969}.
The mapping $\phi \mapsto \phi'$ is an isometric isomorphism of the dual $\cA^*$ of
$\cA$ onto the predual of $\cA^{**},$ which transforms the set of positive functionals  on $\cA$
into the set of normal positive functionals  on $\cA^{**}$ \cite[Corollary 12.1.3 (iii)]{Dixmier1969}.
Below,  
we shall identify the state $\phi$  on $\cA$ and its extension $\phi'$ on $\cA^{**}$.

Considering a $C^*$-algebra $\cA$ as a $C^*$-subalgebra of $\cA^{**}$,
we can define its unitization
$\tilde{\cA}$ as the $C^*$-subalgebra generated by $\cA$ and the unit $\mathbf{1}\in \cA^{**}.$  Note that $\cA$
is a closed two-sided ideal in $\tilde{\cA}$ of co-dimension one. Moreover, $\tilde{\cA}^* = \cA^*\oplus \mathbb{C} \phi_\infty,$
where $\phi_\infty$ is the unique pure state of $\tilde{\cA}$ which vanishes on $\cA.$
Using the last equality it is easy to see that  any norm-closed left ideal $\cI$ of $\cA$ is also closed left ideal in $\tilde{\cA}.$ Except such type closed
left ideals $\tilde{\cA}$ admits a unique non-trivial closed (left) ideal, namely,
$\cI=\cA.$
Moreover,   $\cA$ and $\tilde{\cA}$ have the same open projections (see \cite[Page 354]{Pfitzner}).
Thus equivalence of parts (b) and (e) of Theorem~\ref{main-thm} gives the following property.

\begin{prop}\label{equi} A non-unital $C^*$-algebra $\cA$ has the BCP if and only if its unitization $\tilde{\cA}$ has the BCP.    
\end{prop}

\begin{lemma}\label{idealfor}
Let $\cA$ be a $C^*$-algebra.
Assume that $\cA$  or $\cA_{sa}$ has the BCP. Then there is a separable $C^*$-subalgebra $\cB$
of $\cA$ such that any non-zero closed  left ideal of $\cA$ has a non-zero intersection  with~$\cB.$
\end{lemma}

\begin{proof} We provide the proof for the case when $\cA$ has the BCP.
 The case when $\cA_{sa}$ has the BCP follows from  a similar proof.

Let $\tilde{\cA}$ be the unitization of $\cA$ as above,
let $x_1, \ldots, x_n,\ldots$ be the BCP points of $\cA$ and let $\cB$ be a   separable $C^*$-subalgebra in $\cA,$
generated by a countable set $\{x_n\}_{n\ge 1}.$ Set $\tilde{\cB}=\cB\oplus \mathbb{C}\mathbf{1},$ where $\mathbf{1}$ is the unit
of $\tilde{\cA}.$


Take   a non-zero  open projection $p$ in $\cA^{**}.$ Let us show that the closed left ideal generated by $p$
has a non-zero intersection with $\cB,$
that is, $\left(\cA^{**} p\cap \cA\right)\cap \cB= \cA^{**} p\cap \cB \neq \{0\}.$

Take an element $a\in \cA$ with  norm one such that $0\le a\in \cA^{**}p\cap \cA.$ Since $s(a)$ is an open subprojection of
$p,$  replacing $p$ by $s(a)$ if necessary, 
we may assume that $p=s(a).$

Consider the annihilator $E$ in $\tilde{\cA}^*$ of the left ideal $\cA^{**}p\cap \cA:$
\begin{align*}
E=\left(\cA^{**} p\cap \cA\right)^\perp=\left\{\phi\in \tilde{\cA}^*_+: \phi(p)=0\right\}.
\end{align*}
By \cite[Theorem 3.10.7, Proposition 3.11.9]{Pedersen2018}, $E$ is a weak$^*$ closed  order ideal (in other terminology,
hereditary cone, see \cite{Pedersen2018}) in $\tilde{\cA}^*.$

Set
\begin{align*}
E_\cB=\left\{\phi|_{\tilde{\cB}}: \phi\in E\right\}.
\end{align*}
Let us show that $E_\cB$ is a weak* closed order ideal in $\tilde{\cB}^*.$ Take $\varphi\in \tilde{\cB}^*$ and $\phi\in E$ such that
$0\le \varphi\le \phi|_{\tilde{\cB}}.$ As we have mentioned above $\varphi$ and $\phi|_{\tilde{\cB}}$ can be extended to  normal positive functionals on $\tilde{\cB}^{**}.$ Hence, by the Sakai--Radon--Nikodym \cite[Proposition 5.3.2]{Pedersen2018}, there is an element
$0\le h\le \mathbf{1}$ in $\tilde{\cB}^{**}$ such that
$$
\varphi(x)=\frac{1}{2}\phi\left(hx+xh\right),\, x\in \tilde{\cB}.
$$
Let $\varphi'$ be the extension of $\varphi$ on $\tilde{\cA}$
defined by the  same  formula as above where $x$ runs through the whole algebra
$\tilde{\cA}.$ Since $\phi\in E,$   it follows from the Cauchy--Schwarz inequality\cite[Theorem 3.1.3]{Pedersen2018} that 
$\phi(hp)=\phi(ph)=0.$ Thus, $\varphi'(p)=0,$ that is, $\varphi'\in E.$ This means that $\varphi=\varphi'|_{\tilde{\cB}}\in E_\cB.$
Thus, $E_\cB$ is an order ideal in $\tilde{\cB}^*.$

Since the mapping
$$
\phi\in E \mapsto \phi|_{\tilde{\cB}}\in E_\cB
$$
is  weak$^*$ continuous 
 and $E_1=\left\{\phi\in E: \|\phi\|\le 1\right\}
$ is weak$^*$ compact\cite[Page 56, 3.2.1]{Pedersen2018}, it follows that
$\left\{\phi|_{\tilde{\cB}}: \phi\in E_1\right\}
$
is a weak$^*$ compact convex subset in $\tilde{\cB}^*.$ Thus it is weak$^*$ closed in $\tilde{\cB}^*.$ By the Krein--Smulian Theorem
\cite[Theorem 12.1]{Conway}, $E_\cB$ is weak* closed. Hence, $E_\cB$ is a weak$^*$ closed order ideal in $\tilde{\cB}^*.$

We claim that   $E_\cB$ is a proper order ideal in $\tilde{\cB}^*.$ Since $x_1, \ldots, x_n,\ldots$ are BCP points of $\cA$, it follows that  there exists a number $n$ such that
$\|a-x_n\|_\infty < \|x_n\|_\infty.$
Take a positive number $\varepsilon$ such that
\begin{align*}
\|(a-x_n)^*(a-x_n)\|_\infty & =\|a-x_n\|_\infty^2 <\|x\|_\infty^2-\varepsilon.
\end{align*}
In particular, we have 
\begin{align}\label{ax_n}
a^2 - x_n^* a-a x_n+ x_n^* x_n   & \le (\|x_n\|_\infty^2 -\varepsilon)\mathbf{1}.
\end{align}
By \cite[Theorem 4.3.8]{KR}, there exists a pure state $\phi_n$ on $\tilde{\cA}$ such that
\begin{align}\label{x*x}
\phi_n(x_n^* x_n)=\|x^*_n x_n\|_\infty.
\end{align}
Applying $\phi_n$ to \eqref{ax_n},
we obtain that
\begin{align*}
\phi_n(a^2-x_n^* a-a x_n +x_n^* x_n) & \le \|x_n\|_\infty^2-\varepsilon.
\end{align*}
This together with   \eqref{x*x} and   $\phi_n(a^2)\ge 0$ implies that 
\begin{align*}
2{\rm Re}\phi_n(a x_n) & = \phi_n(ax_n)+\overline{\phi_n(ax_n)}=\phi_n(a x_n + (a x_n)^*) =\phi_n(a x_n +x_n^* a) \ge \varepsilon.
\end{align*}
Using the Cauchy--Schwarz inequality,  we have
\begin{align*}
 \varepsilon^2 & \le 4 {\rm Re}\phi_n(a x_n)^2 \le 4\phi_n\left(a^2\right)\phi_n(x_n^* x_n)=4\phi_n\left(a^2\right)\|x_n^* x_n\|_\infty.
\end{align*}
Thus, $\phi_n(a^2)>0.$ Since $a^2 \le a \le p,$ it follows that
\begin{align}\label{phip}
\phi_n(p)>0.
\end{align}
Further, since $\phi_n$ is a pure state, it follows from  \cite[Proposition 3.13.6]{Pedersen2018} that  there exists a minimal closed projection
$q\in \tilde{\cA}^{**}$ such that $\phi_n(q)=1.$
Minimality of $q$ in $\tilde{\cA}^{**}$ implies that
$qx_n^* x_n q=t_n q,$ where $t_n$ is a non-negative number. 
Noting that 
 $\phi_n(\mathbf{1}-q)=\phi_n(\mathbf{1})-\phi_n(q)=0$, 
by the Cauchy--Schwarz inequality,
we have 
$$
\phi_n(qx_n^* x_n(\mathbf{1}-q))=\phi_n((\mathbf{1}-q)x_n^* x_nq)=\phi_n((\mathbf{1}-q)x_n^* x_n(\mathbf{1}-q))=0.
$$ Therefore,
\begin{align*}
\|x_n^* x_n\|_\infty & = \phi_n(x_n^* x_n)=\phi_n(qx_n^* x_nq)+\phi_n(qx_n^*x_n(\mathbf{1}-q))\\
& +\phi_n((\mathbf{1}-q)x_n^*x_nq) +\phi_n((\mathbf{1}-q)x_n^* x_n(\mathbf{1}-q))\\
&=\phi_n(qx_n^*x_nq)=\phi_n(t_nq)=t_n.
\end{align*}
Thus,
$qx_n^* x_n q=\|x_n^* x_n\|_\infty q,$ and therefore $q\le  e_{\{\lambda\}}=e_{(0, \lambda]}-e_{(0,\lambda)}$,
where $e_{(0, \lambda]}$ and $e_{(0, \lambda)}$ are spectral projections
of $x_n^* x_n$ corresponding to the intervals $(0,\lambda]$ and $(0, \lambda),$ respectively and  $\lambda=\|x_n^* x_n\|_\infty.$
Since $x_n \in \cB,$ it follows that $e_{\{\lambda\}}\in \cB^{**},$ and hence, $q\in \cB^{**}.$ In particular,
the restriction $\phi_n|_{\tilde{\cB}}$ is a state on $\tilde{\cB},$ because $\phi_n(q)=1.$

Let $\varphi$ be a positive functional on $\tilde{\cA}$ such that $\varphi|_{\tilde{\cB}}=\phi_n|_{\tilde{\cB}}.$ Since $q\in \cB^{**}$ and the positive functional $\varphi$ on $\cA$ is identified with  its extension on $\cA^{**}$,  it follows that    
\begin{align}\label{varq}
\varphi(\mathbf{1}-q)=\varphi|_{\tilde{\cB}^{**}}(\mathbf{1}-q)=\phi_n|_{\tilde{\cB}^{**}}(\mathbf{1}-q)=\phi_n(\mathbf{1}-q)=0.
\end{align}
Thus, 
\begin{align}\label{varphiq}
\varphi(q)>0.
\end{align}
By the  minimality of $q$ in $\tilde{\cA}^{**}$, we have 
$qpq=t_pq,$ where $t_p$ is a non-negative number. Moreover, 
since 
 $\phi_n(\mathbf{1}-q)=0,$ it follows from the Cauchy–Schwarz inequality that  $\phi_n(x(\mathbf{1}-q))=0$ for any $x\in \cA^{**}$, 
 and therefore, 
\begin{align*}
0 & \stackrel{\eqref{phip}}{<}  \phi_n(p) = \phi_n(pq)+\phi_n(p(\mathbf{1}-q))=\phi_n(qpq)=t_p\phi_n(q)=t_p.
\end{align*}
 Arguing similarly as  \eqref{varq}~and~\eqref{varphiq}, we obtain that
\begin{align*}
\varphi(p) & = \varphi(qpq)=t_p\varphi(q)>0.
\end{align*}
This means that $\varphi \notin E.$
Since $\varphi$ is an arbitrary positive functional on $\tilde{\cA}$ with $\varphi|_{\tilde{\cB}}=\phi_n|_{\tilde{\cB}},$ it follows that
$\phi_n|_{\tilde{\cB}}\notin E_{\cB}.$
Therefore, $E_\cB\neq {\tilde{\cB}}^*_+,$ that is, $E_\cB$ is a proper weak* closed order ideal in ${\tilde{\cB}}^*.$
By
\cite[Proposition 3.11.9]{Pedersen2018},
there exists a non-zero open projection $e$ in $\tilde{\cB}^{**}$ such that
$$
E_\cB=\left\{\psi\in \tilde{\cB}^*_+: \psi(e)=0\right\}.
$$
As  mentioned above,  $e$ is also an open projection in $\cB^{**}.$
Moreover, 
$$
\tilde{E}=\left\{\varphi\in \tilde{\cA}^*_+: \varphi(e)=0\right\}
$$
is a weak$^*$ closed order ideal in $\tilde{\cA}^*$  \cite[Proposition 3.11.9]{Pedersen2018}. Since   
$
\varphi(e)=\varphi|_{\tilde{\cB}}(e)=0 
$
for every $\varphi\in E$, 
it follows that $E\subseteq \tilde{E},$ and hence, $e\le p.$
The proof is complete.
\end{proof}

\begin{proof}[Proof of Theorem \ref{main-thm}]
The proof follows from the following implications:
\begin{center}
(a)~$\Rightarrow$~(c) and (b)~$\Rightarrow$~(c) (Lemma~\ref{idealfor});
\end{center}
\begin{center}
(c)~$\Rightarrow$~(b) (Lemma~\ref{bcpforsa}); (c)~$\Rightarrow$~(a) (Lemma~\ref{bcpforA}).
\end{center}
The proof is complete.
\end{proof}

\begin{remark}

As we have mentioned above,   $\cA$ and $\tilde{\cA}$ have the same open projections (see e.g.  \cite[Page 354]{Pfitzner}).
Therefore,  
the proof of Theorem~\ref{main-thm} shows that $\cA$ has the BCP/UBCP if and only if
its unitization $\tilde{\cA}$ has the BCP/UBCP.
\end{remark}

Let us recall  non-commutative versions of the notions of closure of subsets  and
dense subsets of topological spaces.

If $e\in \cA^{**}$ is an arbitrary  projection,
 then its closure $\bar{e}$ is defined as the smallest closed projection
 $q\in \cA^{**}$ with $q\ge e$ \cite{Akemann69}.

  Let $p\in \cA^{**}$ be an open projection. Recall \cite{PZ98} that a projection $e\le p$ is dense in $p$ if the closure of $e$ in $\left(\cA \cap p\cA^{**}p\right)^{**}$ is $p,$ that is, if there is no non-zero $a\in \left(\cA \cap p\cA^{**}p\right)_+$
with $ae=0,$ or, equivalently, if there is no non-zero open projection majorized by $p-e.$

Now, we  prove that the condition~(e) in Theorem~\ref{main-thm} is equivalent to the following
condition~(f).
\begin{enumerate}
\item[(f)] {\it there exists a separable $C^*$-subalgebra $\cB$ in $\cA$ such that any non-zero open projection in $\cA^{**}$ contains a dense open subprojection from $\cB^{**}.$}
\end{enumerate}

It suffices to show the implication (e)~$\Rightarrow$~(f).
Let $p\in \cA^{**}$ be a non-zero open projection. By condition~(e), the projection $p$ contains a non-zero open subprojection
from $\cB^{**}.$ Let $q$ be the supremum of all such subprojections of $p$. By \cite[Proposition II.5]{Akemann69}, $q$ is an open projection
in $\cB^{**}.$ Assume that $q$ is not dense in $p.$ Then $p-q$ contains a non-zero open projection in $\cA^{**}.$
Again by condition~(e) we can find a non-zero open projection $q_0$ in $\cB^{**}$ such that $q_0\le p-q.$ Since $q$ and $q_0$ are orthogonal, it follows that $q+q_0$ is an open projection in $\cB^{**}$ and
$q<q+q_0\le p.$ This contradicts the choice of the projection  $q.$ Hence, 
$q$ is dense in $p.$

It is known \cite[Corollary 2.6]{CCL} that BCP is not heritable by its closed subspaces. However, Theorem~\ref{main-thm} allows us to show that for hereditary $C^*$-subalgebras, the BCP is heritable.

Recall that \cite{Murphy} a $C^*$-subalgebra $\cC$ of a $C^*$-algebra $\cA$ is said to be hereditary if for
$x \in \cA$ and $y \in  \cC$ the inequalities $0\le x\le y$ implies $x\in \cC.$
By \cite[Theorem~3.2.1]{Murphy} any hereditary $C^*$-subalgebra $\cC$ of $\cA$ has the form
$p\cA^{**}p\cap \cA,$ where $p$ is an open projection in $\cA^{**}.$

 \begin{corollary}\label{hereditary}
Let $\cC$ be a hereditary $C^*$-subalgebra of $\cA.$ If $\cA$ has the BCP/UBCP, then $\cC$ has also the BCP/UBCP.
\end{corollary}

\begin{proof}
Let $\cC=e\cA^{**}e\cap \cA$ be a hereditary $C^*$-subalgebra of $\cA,$ where  $e$ is an open projection in $\cA^{**}.$
Since $\cA$ has the BCP, there exists a separable $C^*$-subalgebra  $\cB$   in $\cA$ satisfying  the condition~(c) of Theorem~\ref{main-thm}.
Then 
$\cC_0=e \cA^{**} e \cap \cB$ is a separable $C^*$-subalgebra in $\cC.$
Let $p$ be a non-zero open projection in $\cC.$ Then $p\le e$ and $p$ is an open projection in $\cA^{**}.$
By condition (c) of Theorem~\ref{main-thm}, we obtain that  the intersection $p \cA^{**} p \cap \cB$ is non-zero.
Taking into account that $p\le e$ we have $p\cA^{**}p\cap \cA =p \cC^{**}p\cap \cA.$ Hence,
$$
\{0\}\neq p\cA^{**}p\cap \cB=\left(p\cA^{**}p\cap \cA\right)\cap \cB=p\cC^{**}p\cap \left(e\cA^{**}e\cap \cB\right)=p\cC^{**}p\cap \cC_0.
$$
In other words,  any closed left ideal in $\cC$ intersects with the separable $C^*$-subalgebra $\cC_0.$ Hence, by Theorem~\ref{main-thm}~(c), $\cC$ has the UBCP. The proof is complete.
\end{proof}

It is natural to ask   how to find or construct $C^*$-algebras having the BCP/UBCP.
Below, we  show that the multiplier algebra of a non-unital separable $C^*$-algebra is an 
example  of a non-separable $C^*$-algebra  having the BCP/UBCP.

There are several equivalent
definitions of the multiplier algebra of a $C^*$-algebra (see \cite{Murphy, Pedersen2018}).
For our purpose, it is useful to use the definition given by Akemann, Pedersen, and Tomiyama in \cite{APT73}.

Recall that the multiplier algebra $M(\cA)$ of a $C^*$-algebra is  the idealizer
of $\cA$ in $\cA^{''}\equiv \cA^{**},$ that is, the largest $C^*$-subalgebra
of $\cA^{''}$ in which $\cA$ is an ideal \cite{APT73}.

By \cite[Proposition 2.3]{APT73}, each non-zero hereditary
$C^*$-subalgebra $\cB$ of $M(\cA)$ has a nonzero intersection with $\cA.$
Using this property and Theorem~\ref{main-thm}~(c), we obtain  the  following result.

\begin{corollary}
Let $\cB$ be a non-unital separable $C^*$-algebra and let $\cA$ be a $C^*$-algebra such that $\cB\subseteq \cA\subseteq M(\cB).$
Then $\cA$ has the BCP/UBCP.
\end{corollary}

\begin{proof} Firstly, 
note that,  by \cite[Page 103, 3.12.12]{Pedersen2018}, $M(\cB)$ is non-separable.

Let $p$ be a non-zero  open projection in $\cA^{''}\subseteq M(\cB)''.$
By \cite[Proposition 2.3]{APT73}, the  hereditary
$C^*$-subalgebra $pM(\cB)^{''} p\cap M(\cB)$ of $M(\cB)$ has a nonzero intersection with $\cB.$
Therefore, there exists a non-zero positive element $x\in \cB$ such that $x\le p.$
Hence, by Theorem~\ref{main-thm}~(c), $\cA$ has the BCP/UBCP.
The proof is completed.
\end{proof}

 Since $\ell_\infty$ is the multiplier algebra of $c_0,$ we obtain that any $C^*$-algebra $\cA$ such that
 $c_0\subseteq \cA \subseteq \ell_\infty$ has the UBCP (see \cite[Example 3.4]{Cheng}). More generally,
 let $H$ be a separable Hilbert space and
 let $K(H)$ be the ideal of compact operators in $B(H).$  Since $K(H)^{**}=B(H)$ and $K(H)$ is an ideal in $B(H),$ it follows that $B(H)$ is the multiplier algebra of $K(H).$ Therefore,}
  any $C^*$-algebra $\cA$ such that
 $K(H)\subseteq \cA \subseteq B(H)$ has the UBCP (see also \cite[Corollary 3.1]{LLLZ}).

\begin{example} Let us consider $C^*$-algebras $C[0,1]$ and $L_\infty[0,1].$
The second one contains a norm closed  ideal $\cI$ such that
$\cI \cap C[0,1]=\{0\}.$
Indeed, take a Smith--Volterra--Cantor set $E,$ which is a  nowhere dense
subset in $[0,1]$ with a positive Lebesque measure. Then,
the indicator function $\chi_E$ is a non-zero projection in $L_\infty[0,1].$ The ideal $\cI=L_\infty[0,1]\chi_E$ has zero intersection
with $C[0,1].$
Indeed,  let $x\in C[0,1]\cap L_\infty[0,1]\chi_E,$ that is, $x=x\chi_E.$ Thus, $x(t)=0$ for all $t\notin E.$
Assume that $x\neq 0.$ Since $x$ is continuous, there exists an open interval
$U\subset [0,1]$ such that $x(s)\neq 0$ for all $s\in U.$ The Smith--Volterra--Cantor set contains no open intervals and therefore
there is a point $s_0\notin E$  such that  $s_0 \in U,$ that is, $x(s_0)\neq 0.$ 
This contradicts the fact that 
  the function
$x$ vanishes outside of  $E.$ Hence,  $x=0.$
\end{example}

Let $K$ be a topological space. A collection of non-empty open subsets
$\mathcal{U} = \left\{U_\alpha\right\}_{\alpha\in  A}$ of $K$ is called a $\pi$-base (weak base) for $K$
if every non-empty open subset
of $K$ contains some $U_\alpha$ in $\mathcal{U}.$
The $\pi$-weight $\pi w (K)$ of $K$ is defined as
$$
\pi w(K) = \min|\left\{\mathcal{U}: \mathcal{U} \,\, \mbox{is a}\,\, \pi\mbox{-base for} \,\, K\right\}| + \aleph_0,
$$
where $\aleph_0$ is the countable cardinal \cite[Page 15]{T}.

Recall that  a state $\phi$ on a $C^*$-algebra $\cA$ is pure if it has the property that
whenever $\varphi$ is a positive linear functional on $\cA$ such that $\varphi \le \phi,$
there is a number $t \in  [0, 1]$ such that $\varphi = t\phi$ \cite[Page 144]{Murphy}, \cite{KR}.
Denote by $P(\cA)$ the set of all pure states of $\cA.$

For an element $x\in \cA_{sa}$ set
\begin{align}\label{xa}
U_x=\left\{\phi \in P(\cA): \phi(x)>0\right\}.
\end{align}
By the Choquet Lemma (see \cite[Page 355]{Dixmier1969}, \cite[Lemma 3.40]{FHHSPZ} or \cite[Lemma 5.2.6]{Saito-Wright}) the system $\left\{U_x: x\in \cA_{sa}\right\}$ is a base of weak*-topology on $P(\cA).$ Therefore, for any
non-empty weak$^*$-open subset $U$ in $P(\cA)$, there exists a non-empty  open subset $U_x$
of the form \eqref{xa} such that $U_x\subseteq U.$

\begin{lemma}\label{p(a)}
Let $\cA$ be a non-unital $C^*$-algebra. Then $\pi w (P(\tilde{\cA}))= \pi w (P(\cA)).$
\end{lemma}

\begin{proof}
Let $\tilde{\cA}$ be the unitization of $\cA$ and let ${\tilde{\cA}}^*=\cA^*\oplus \mathbb{C}\phi_\infty.$ Let us first show that $\phi_\infty$ is not an isolated point of $P(\tilde{\cA}).$ Take an open set $U_x$ of the form \eqref{xa} such that $\phi_\infty \in U_x,$
where $x\in \tilde{\cA}_{sa}.$ Since $U_x\neq \emptyset,$ it follows that $x^+\neq 0.$  Taking into account
that $s(x^+)$ is an open projection in both $\tilde{\cA}^{**}$ and $\cA^{**}$ \cite[Page 354]{Pfitzner}, we may 
take a norm one  positive element $y\in \cA$
such that $y\le s(x^+).$ There exists a pure state $\varphi\in \cA^*$ such that $\varphi(y)=1$\cite[Theorem 4.3.8]{KR}. 
Then,  $1\ge \varphi(s(x^+))\ge \varphi(y)=1,$ and hence $\varphi(s(x^+))=1$ and $\varphi(s(x^-))=0.$ 
Thus,
$\varphi(x)>0.$ This means that $\varphi\in U_x \cap P(\cA),$ and hence $\phi_\infty$ is not an isolated point of $P(\tilde{\cA}).$

Since any neighborhood of $\phi_\infty$ intersects with $P(\cA),$
it follows that any $\pi$-base of $P(\cA)$ is also $\pi$-base for $P(\tilde{\cA}).$
Conversely, if $\left\{U_\alpha\right\}_{\alpha\in  A}$ is a $\pi$-base of $P(\tilde{\cA}),$ then
$\left\{U_\alpha\cap P(\cA)\right\}_{\alpha\in  A}$ is a $\pi$-base of $P(\cA).$ 
Thus,  we obtain that
$\pi$-weights of $P(\tilde{\cA})$ and $P(\cA)$ are coincide. The proof is complete.
\end{proof}

Now, we present the following topological criterion for the BCP of  $C^*$-algebras, which extends \cite[Theorem 2.1]{LLLZ} and \cite[Theorem 3.8]{HKL2023}.

\begin{theorem}\label{bcptopcr}
Let $\cA$ be a  $C^\ast$-algebra. The following statements are equivalent:
\begin{enumerate}
\item $\cA$  has the BCP/UBCP;
\item $\cA_{sa}$  has the BCP/UBCP;
\item the pure state set $P(\cA)$  has a countable $\pi$-base.\footnote{hyperseparable in the sense defined by Wright \cite{Wright1976-1}.}
\end{enumerate}
\end{theorem}

\begin{proof} By  Theorem~\ref{main-thm},  it suffices to show the equivalence $(2) \Leftrightarrow (3).$

 By Lemma~\ref{p(a)}, $P(\cA)$ has a countable $\pi$-base if and only if $P(\tilde{\cA})$ has a countable $\pi$-base. Therefore, by Proposition~\ref{equi}, we may assume that $\cA$ is unital.

$(2) \Rightarrow (3).$ Let $\cB$ be a unital separable $C^*$-subalgebra in $\cA$ satisfying  Condition (c) of Theorem~\ref{main-thm}  and
let $\{x_n\}_{n\ge 1}$ be a norm dense subset in $\cB_{sa}.$

Let $U$ be a non-empty weak$^*$-open subset in $P(\cA).$
By the Choquet Lemma \cite[Lemma 3.40]{FHHSPZ}, there exists a self-adjoint element $x\in \cA_{sa}$ such that
$\emptyset\neq U_x\subseteq U,$ where $U_x$ is a weak$^*$-open subset of the form \eqref{xa}.
Since $\displaystyle U_x=U_{\frac{x}{\|x\|_\infty}},$ we may assume that $\|x\|_\infty=1.$

Since $U_x$ is non-empty, it follows that  the positive part $x^+$ of the element $x$ is non-zero.
Take a rational number $\epsilon$ such that  $0<3\epsilon<\|x^+\|_\infty.$ The spectral  projection
$p=e_{\left(3\epsilon, \|x^+\|_\infty\right)}(x^+)$ of the element $x^+$ is an open projection such that
\begin{align}\label{epsi}
x^+ p \ge  3\epsilon p.
\end{align}
By  Theorem \ref{main-thm} (e),
 there exists a non-zero open projection $q$ in $\cB^{**}$ such that
$q\le p.$ 
There exists a non-zero closed subprojection $e\in \cB^{**}$   such that  $e\le q$ \cite[Proposition II.2]{Akemann69}.
Since $\cB$ is unital, it follows from 
the  non-commutative Uryshon's Lemma~\cite[Theorem I.1]{Akemann70} that 
there are elements $a, b\in \cB$ such that $0\le a, b\le \mathbf{1}$ and
\begin{align}\label{aeq}
ae=e,\,\,\, a(\mathbf{1}-q)=0,
\end{align}
\begin{align}\label{bqe}
b(\mathbf{1}-q)=\mathbf{1}-q,\,\,\, eb=0.
\end{align}
Then, we have
$$
3\epsilon a \stackrel{\eqref{aeq}}{\le} 3\epsilon q \le 3\epsilon p \stackrel{\eqref{epsi}}{\le} x^+ p \le x^+
$$
and
$$
b \stackrel{\eqref{bqe}}{\ge} \mathbf{1}-q\ge \mathbf{1} -s(x^+)\ge s(x^-)\ge x^-.
$$
Thus,
$$
3\epsilon a-b \le x^+-x^-=x.
$$
Since $a,b\in \cB$, it follows that there exists $x_n$ such that
$$
\left\|3\epsilon a-b -x_n\right\|_\infty < \epsilon,
$$
equivalently, 
\begin{align}\label{bep}
-\epsilon\mathbf{1} \le 3\epsilon a-b -x_n \le \epsilon \mathbf{1}.
\end{align}
Hence, 
$$
x_n-\epsilon \mathbf{1} \le 3\epsilon a-b \le x,
$$
and therefore
$$
U_{x_n-\epsilon\mathbf{1}} \subseteq U_{3\epsilon a-b}\subseteq U_{x}.
$$

Let us show that $U_{x_n-\epsilon\mathbf{1}}$ is non-empty. Indeed, the relations
\begin{align*}
e\left(x_n-\epsilon\mathbf{1}\right) e \stackrel{\eqref{bep}}{\ge} e\left(3\epsilon a-b-2\epsilon \mathbf{1}\right)e\stackrel{\eqref{aeq},\eqref{bqe}}{=}3\epsilon e-2\epsilon e=\epsilon e,
\end{align*}
imply  that the positive part of the element $x_n-\epsilon\mathbf{1}$ is non-zero and hence the above
weak$^*$-open subset is non-empty.
Thus, 
$$
\emptyset \neq U_{x_n-\epsilon\mathbf{1}}\subseteq U_x.
$$
Hence, the countable  system
$$
\left\{U_{x_n-\epsilon\mathbf{1}}: n\ge 1, \, \epsilon \in \mathbb{Q}\right\}
$$
is a $\pi$-base of $P(\cA).$

$(3) \Rightarrow (2).$ Let $\left\{U_n\right\}_{n\ge 1}$ be a countable $\pi$-base of non-empty weak$^*$-open  subsets of $P(\cA)$. By the Choquet Lemma \cite[Page 355]{Dixmier1969},
for any $n$ there exists a non-empty weak$^*$-open set $U_{b_n}$ of the form \eqref{xa} such that $U_{b_n}\subseteq U_n$. Moreover, the  countable system $\{U_{b_n}\}_{n\ge 1}$ forms a $\pi$-base of $P(\cA)$.
Let $\cB$ be a unital separable $C^*$-subalgebra in $\cA$ generated by the subset $\{b_n\}_{n\ge 1}$ and $\mathbf{1}$.
Since $U_{b_n}$ is non-empty, the positive part $b_n^+$ of $b_n$ is non-zero for all $n\ge 1.$
Moreover,
since $U_y=U_{ty}$ for all $y\in A_{sa}$ and $t>0,$ we may assume that $\|b_n^+\|_\infty=1$ for all $n\ge 1.$

Take a countable norm-dense  subset $\{x_n\}_{n\ge 1}$ in the ball of radii $r=5$ of $\cB_{sa}.$ We claim that it is a set of  UBCP points for $\cA_{sa}.$

Take an element $x$ from the unit sphere of $\cA_{sa}.$ We may assume that
$\|x\|_\infty =\|x^+\|_\infty=1,$ otherwise we may replace $x$ with $-x.$ Then,
$U_{x-\frac{1}{2}\mathbf{1}}$ is non-empty.
Since $\left\{U_{b_n}\right\}_{n\ge 1}$ is a $\pi$-base of $P(\cA),$
there exists an element $b=b_n$ such that
$$
U_b\subseteq U_{x-\frac{1}{2}\mathbf{1}}.
$$
Taking a non-zero open projection $p=e_{\left(\epsilon, \|b\|_\infty\right)}(b),$
where $\displaystyle \epsilon \in \left(\frac{1}{2}, 1\right),$ we have
\begin{align}\label{psb+}
p\le s(b^+)\le \mathbf{1}-s(b^-)
\end{align}
and
\begin{align}\label{b+p}
b^+ p \ge \epsilon p.
\end{align}
Then, 
$$
\epsilon p-(\mathbf{1}-p) \stackrel{\eqref{b+p}}{\le}   b^+ p - \mathbf{1}+p  \stackrel{\eqref{psb+}}{\le} b^+ p- s(b^-)\le b^+-b^-=b,
$$
and hence
$$
U_{(1+\epsilon)p-\mathbf{1}}\subseteq U_b\subseteq U_{x-\frac{1}{2}\mathbf{1}}.
$$
Take a positive element $y$ from $p \cB^{**}p\cap \cB$ with  the norm
\begin{align}\label{lamep}
\|y\|_\infty=\lambda=\frac{3(1+\epsilon)}{2\epsilon}+\frac{\epsilon}{2}.
\end{align}
Noting  that $1/2<\epsilon<1$, we have 
\begin{align}\label{fracl}
\frac{3}{2}<\lambda=\frac{3}{2}\left(1+\frac{1}{\epsilon}\right)+\frac{\epsilon}{2}< \frac{3}{2}\left(1+2\right)+\frac{1}{2}=5.
\end{align}

Let us estimate the norm
$\|x-y\|_\infty.$
Take an arbitrary  $\phi\in P(\cA).$

We shall consider the following possible two cases.

{\it Case 1: $\phi\in U_{(1+\epsilon)p-\mathbf{1}}.$} In this case, we have 
$\phi \in U_{x-\frac{1}{2}\mathbf{1}},$ and hence $1/2<\phi(x)\le 1.$
If $\phi(y)\ge \phi(x),$ then
\begin{align*}
|\phi(y)-\phi(x)| & = \phi(y)-\phi(x)\le \lambda-\phi(x)<\lambda-1/2,
\end{align*}
(note that
$0\le \phi(y)\le \lambda\phi(p)\le \lambda$ and $\phi(x)>\frac{1}{2}$). 
If $\phi(y) <\phi(x),$ then
\begin{align*}
|\phi(y)-\phi(x)| & = \phi(x)-\phi(y)\le \phi(x) \le 1 \stackrel{\eqref{fracl}}{<} \lambda-\frac{1}{2}.
\end{align*}

{\it Case 2: $\phi\notin U_{(1+\epsilon)p-\mathbf{1}}.$} Then $\displaystyle \phi(p)\le \frac{1}{1+\epsilon}.$ Since $0\le y \le \lambda p,$
it follows that \begin{align*}
\phi(y) & \le \lambda\phi(p)\le \frac{\lambda}{1+\epsilon}.
\end{align*}
We have
\begin{align*}
|\phi(y)-\phi(x)| & \le |\phi(y)|+|\phi(x)|\le \frac{\lambda}{1+\epsilon}+1= \frac{\lambda}{1+\epsilon}+\frac{3}{2}-\frac{1}{2} \\ & =\frac{2\lambda+3(1+\epsilon)}{2(1+\epsilon)}-\frac{1}{2} \stackrel{\eqref{lamep}}{<} \frac{2\lambda +2\epsilon \lambda}{2(1+\epsilon)}-\frac{1}{2}=\lambda-\frac{1}{2}.
\end{align*}
Therefore, in both cases, we have
\begin{align}\label{x-y}
|\phi(y)-\phi(x)| & <\lambda-\frac{1}{2}
\end{align}
for all $\phi\in P(\cA).$ 
By \cite[Theorem 4.3.8]{KR}, 
there exists a pure state $\phi_{x, y}$ such that
$$
\|x-y\|_\infty =|\phi_{x, y}(x-y)|\stackrel{\eqref{x-y}}{<} \lambda-\frac{1}{2}=\|y\|_\infty-\frac{1}{2}.
$$
Set
\begin{align}\label{def delta}
\delta:=\lambda-\frac{1}{2}-\|x-y\|_\infty.
\end{align}
Since the subset $\{x_n\}_{n\ge 1}$ is norm dense in the ball of radii $r=5$ of $\cB_{sa}$, there exists  an element $x_n$ such that
$$
\|y-x_n\|_\infty<\frac{\delta}{2}.
$$
Hence, we have 
\begin{align}\label{xn greater}
\|x_n\| \ge  \|y\|_\infty -\|x_n-y\|_\infty > \|y\|_\infty -\frac{\delta}{2}=\lambda-\frac{\delta}{2}.
\end{align}
Therefore,  
$$
\|x-x_n\|_\infty \le \|x-y\|_\infty+\|y-x_n\|_\infty\stackrel{\eqref{def delta}}{<}\lambda-\frac{1}{2}-\delta+\frac{\delta}{2}=\lambda -\frac{\delta}{2}-\frac{1}{2}\stackrel{\eqref{xn greater}}{<} \|x_n\|_\infty-\frac{1}{2}.
$$
This proves that 
$
\{x_n\}_{n\ge 1}
$
is a    system of  UBCP points for $\cA_{sa}.$ The proof is complete.
\end{proof}
\begin{remark}

Theorem~\ref{bcptopcr} provides an alternative proof for Corollary~\ref{hereditary}.
Indeed, let $\cC=p\cA^{**}p\cap \cA$ be a hereditary $C^*$-subalgebra of $\cA,$ where
$p$ is a non-zero open projection in $\cA^{**}.$  Take a weak$^*$-open subset in $P(\cA)$ defined as
$$
U=\left\{\phi\in P(\cA): \phi(p)>\frac{1}{2}\right\}.
$$
By \cite[Corollary 4.1.6]{Pedersen2018}, the restriction of a pure state of $\cA$ to a hereditary $C^*$-subalgebra $\cC$ is a multiple
of a pure state on $\cC,$ and hence the mapping $\tau: U\to P(\cC)$ defined as
$$
\phi\in U \mapsto \frac{1}{\phi(p)}\phi|_\cC \in P(\cC)
$$
is continuous with respect to $w^*$-topology.
By \cite[Proposition 3.1.6 and Lemma~4.1.7]{Pedersen2018}, any $\varphi\in P(\cC)$ admits a unique extension $\tilde{\varphi}$ as a pure state on $\cA,$ in particular, $\tilde{\varphi}\in U,$ and therefore, $\tau$ is surjective.
Let $U_x$ be a weak$^*$ open subset in $U$ of the form~\eqref{xa}.
Then, $\tau(U_x)=P(\mathcal{C})\cap U_{x},$ and hence, $\tau(U_x)$ is a weak$^*$ open subset in  $P(\mathcal{C}).$
Therefore, if $\left \{ V_{n} \right \}_{n \geq 1}$ is a countable $\pi $-base of $P\left (\mathcal{A}\right ),$ then $\left \{ \tau \left (V_{n}\right ) : V_{n} \subseteq U \right \}$ is a countable $\pi $-base for $P\left ( \mathcal{C}\right ).$
By Theorem~\ref{bcptopcr}, we obtain that $\cC$ has the BCP/UBCP.
\end{remark}

\begin{remark}

Let $K$ be a locally compact Hausdorff space and let $C_0(K)$ be the $C^*$-algebra of all complex-valued continuous functions on $K$ vanishing at infinity. It is well-known \cite[Theorem 1.3.3]{Murphy} that any maximal closed ideal in $C_0(K)$ has the form
$$
\cI_{t_0}=\left\{x \in C_0(K): x(t_0)=0\right\},
$$
where $t_0\in K.$ Since any norm closed ideal in $C_0(K)$ is an intersection of some family of maximal ideals (see \cite[Theorem 2.9.5]{Dixmier1969} or \cite[Lemma 3.13.5]{Pedersen2018}), any norm closed ideal in $C_0(K)$ has the form
$$
\cI_F=\left\{x \in C_0(K): x(t)=0,\,\, \forall\, t \in F\right\},
$$
where $F$ is a closed subset in $K$.

Therefore, if $\cA=C_0(K),$ then the open subsets of $K$ correspond to the closed ideals of $C_0(K).$ 
Thus, the open projections in
$C_0(K)''$ correspond to the open subsets of $K.$ More precisely, if $p\in C_0(K)''$ is an open projection and
 $\{x_i\}_{i\in I}$ is an increasing net of positive functions  in $C_0(K)$ such that $x_i \uparrow p,$ 
 then
\begin{align}\label{abelopen} 
p \mapsto \cU_p:=\left\{t\in K: x_i(t)>0,\, i \in I\right\}
\end{align}
is a one-to-one correspondence between the set of all open projections from $C_0(K)''$ and the set of all 
open subsets in $K.$
\end{remark}
\section{Applications}

 In this section, we apply Theorems~\ref{main-thm} and~\ref{bcptopcr} to three classes  of $C^*$-algebras: 1) corona algebras, 2) $C^*$-algebras that contain the ideal of compact operators, and 3) AW*-algebras.

 \subsection{The BCP of Corona algebras}
Recall that a $C^*$-algebra is called a countable decomposable, if every
family $\{a_i\}_{i\in I}\subset \cA_+\setminus\{0\},$ such that
$a_ia_j=0$ for $i\neq j,$ is at most countable \cite{PZ98}.
For an infinite set $I$, we  denote by $c_0(I)$ the $C^*$-algebra as follows:
$$
c_0(I)=\Big\{x: I\to \mathbb{C}\, |\, \sup\limits_{i\in I}|x(i)|<\infty,\, \forall\varepsilon>0, \, \{i\in I: |x(i)|\ge \varepsilon\} \,\, \mbox{is a finite set} \Big\}.
$$

Theorem~\ref{main-thm} implies the following property.

\begin{proposition}\label{sigma-finite}
If $\cA_{sa}$ or $\cA$ has the BCP, then $\cA$ is countable decomposable. In particular, any
family of non-zero mutually orthogonal open projections in $\cA^{**}$ is at most countable.
\end{proposition}

\begin{proof} Take an arbitrary family of non-zero mutually orthogonal positive elements $\{x_i\}_{i\in I}$ in $\cA.$
By Theorem~\ref{main-thm}, there is a separable $C^*$-subalgebra $\cB$ in $\cA$ such that any intersection
$p_i\cA^{**} p_i \cap \cB$ is non-zero, where $p_i=s(x_i)$ for all $i\in I.$
Thus, the separable $C^*$-algebra $\cB$ contains a copy
of $c_0(I),$ which is impossible if the  set $I$ is uncountable. Hence, $I$ must be finite or countable. The proof is complete.
\end{proof}

Let us consider the quotient $C^\ast$-algebra $\ell_\infty/c_0.$ By \cite[Corollary 2.5]{CCL},
$\ell_\infty/c_0$ fails the~BCP.

On the other hand, it is well-known that
$$
\ell_\infty/c_0\cong C(\beta \mathbb{N}\setminus \mathbb{N}),
$$
where $\beta\mathbb{N}$ is the Stone--\v{C}ech compactification of countable discrete topological space
$\mathbb{N}$ of integers and $\beta \mathbb{N}\setminus \mathbb{N}$ the remainder compact of $\beta \mathbb{N}.$
Since the $\pi$-weight of  $\beta \mathbb{N}\setminus \mathbb{N}$ is uncountable \cite[Page 15]{T},
it follows \cite[Theorem 2.1]{LLLZ}   that
$C(\beta \mathbb{N}\setminus \mathbb{N})$ fails the BCP.

Let $H$ be  a separable infinite-dimensional
Hilbert space.  
The  Calkin algebra $C(H):=B(H)/K(H)$, the quotient of $B(H) $  by the ideal $K(H)$ of compact operators,  is 
a non-commutative version of $\ell_\infty/c_0$.
Now,   we shall show that a generalization of the Calkin algebra, the  so-called corona algebras,  also fails the BCP.

Let $\cA$ be a $\sigma$-unital (having strictly positive element or equivalently, admitting a countable approximate unit) $C^*$-algebra, then the quotient $C^*$-algebra $M(\cA)/\cA$ is called {\it the corona algebra} of $\cA.$
These nonseparable $C^*$-algebras play a pivotal role in the theory of extensions
and have a number of useful properties resembling those of the Calkin
algebra $B(H)/K(H),$ which indeed is the corona algebra for $K(H)$ (see \cite[Page 114]{Pedersen2018}).

\begin{theorem}\label{corona}
Let $\cA$ be a non-unital separable $C^*$-algebra. Then the corona algebra $M(\cA)/\cA$ fails the BCP.
\end{theorem}

\begin{proof} Since $\cA$ is norm-separable, it follows from  \cite[Proposition 3.10.5 and 1.4.3]{Pedersen2018} that 
$\cA$ contains a strictly positive element  $h.$
Let ${\rm sp}(h)\subseteq \left[0, \|h\|\right]$ be the spectrum of $h$ and let $X={\rm sp}(h)\setminus \{0\}.$
Consider the Stone--\v{C}ech compactification $\beta X$ of $X$ and
$\beta X\setminus X$ the remainder of $X.$  By the proof of Theorem 2.7 from \cite{APT73},
we obtain that the $C^*$-algebra $C(\beta X\setminus X)\cong C(\beta X)/C_0(X)$ is a $C^*$-subalgebra in $M(\cA)/\cA.$

Note that  $X$ is locally compact since ${\rm sp}(h)$ is compact.
Since $\cA$ has no unit, it follows that $0$ is not an isolated point of ${\rm sp}(h),$ and hence,
$0$ is an accumulation point of $X.$ Thus, $X={\rm sp}(h)\setminus \{0\}$ admits an unbounded continuous real-valued
functions, and hence,  it is not a pseudocompact. Therefore, by \cite[Corollary 3.2]{CG64} the space $\beta X\setminus X$
contains a family of continuum cardinality consisting of pairwise
disjoint non-empty open sets $U_i, i\in I$.
Then the system $\{U_i\}_{i\in I}$ 
 determines an uncountable system of mutually disjoint non-zero open projections in $C(\beta X\setminus X)^{**}$
(see \eqref{abelopen}). 
 Since $C(\beta X\setminus X)$ is a $C^*$-subalgebra of $M(\cA)/\cA,$
the bidual   $\left(M(\cA)/\cA\right)^{**}$ contains a family of pairwise orthogonal non-zero open projections of cardinality continuum. Hence,
by Proposition~\ref{sigma-finite} $M(\cA)/\cA$ fails the BCP. The proof is completed.
\end{proof}

It should be noted that the separability of $\cA$ is essential in Theorem~\ref{corona} for 
 $M(\cA)/\cA$ to 
fail the BCP . Indeed, take a so-called long line topological space $L$ and consider a $C^*$-algebra $C_0(L).$ It is known that $C_0(L)$ is not separable and
$M(C_0(L))/C_0(L) =\mathbb{C}$ \cite[Page 115]{Pedersen2018}, in particular,
$M(C_0(L))/C_0(L) =\mathbb{C}$ has the BCP.

\subsection{The BCP for $C^*$-algebras containing $K(H)$}

Let $H$ be a Hilbert space and let $B(H)$ be the $C^*$-algebra of all bounded linear operators on $H.$

A closed linear  subspace $K$ of $H$ is invariant for a subset $\cA \subset  B(H)$
if it is invariant for every operator in $\cA.$ If $\cA$ is a $C^\ast$-subalgebra of $B(H),$
it is said to be irreducible, or to act irreducibly on $H,$ if the only closed linear
subspaces of $H$ that are invariant for $\cA$ are $0$ and $H.$

It is known that  if $\cA$ is a $C^\ast$-algebra acting irreducibly on a Hilbert
space $H$ and having non-zero intersection with $K(H),$ then $K(H) \subseteq  \cA$ (see \cite[Theorem 2.4.9]{Murphy}).

\begin{proposition}\label{k(h)}
Let $\cA$ be a   $C^\ast$-subalgebra of $B(H)$ such that $K(H)\subseteq \cA.$ Then $\cA$ has the BCP/UBCP if and only if
$H$ is separable.
\end{proposition}

\begin{proof}
Assume that $H$ is non-separable. Let us show that $\cA$ fails  the BCP.
We may  take uncountable mutually minimal projections $\{p_i\}_{i\in I}$ in $B(H).$
Since
$$
p_i\in K(H)\subseteq \cA \subseteq \cA^{**},
$$
it follows from  Proposition~\ref{sigma-finite} that  $\cA$ fails the BCP.

If $H$ is separable, then $K(H)$ is a separable $C^*$-subalgebra of $\cA$
and any non-zero closed left ideal of $\cA$ intersects with $K(H).$
 By Theorem~\ref{main-thm}  (see also \cite[Corollary 3.1]{LLLZ}),
 $\cA$ has the BCP/UBCP.  The proof is complete.
\end{proof}

Let $\cA$ be a $C^*$-subalgebra of the compact operators on some Hilbert space. It is well-known \cite[Theorem 1.10.8]{Davidson}
that there are Hilbert spaces $H_i$ of dimension $\gamma_i$  ($i\in I$) and non-negative integers $k_i$  so
that
\begin{align}\label{compact}
\cA\cong \sum\limits_{i\in I}\oplus K(H_i)^{(k_i)}.
\end{align}
By \cite[Theorem 2.8]{LZ2020},
 the $\ell_\infty$-direct sum of countably many  normed spaces has the BCP if and only
if each summand has the BCP. Therefore, by Propositions~\ref{sigma-finite} and~\ref{k(h)}, we obtain that $\cA$ has the BCP if and only if
$I$ is at most countable and $\gamma_i$ is finite or countable. So, we have proved the following result.

\begin{corollary} Let $\cA$ be a $C^*$-algebra of the form \eqref{compact}. Then
$\cA$  has the BCP if and only if
$I$ is at most countable and $\gamma_i$ is finite or countable.
\end{corollary}

\subsection{The BCP of $AW^*$-algebras}

Kaplansky introduced $AW^*$-algebras as an algebraic generalisation of von Neumann
algebras and  showed that the Murray--von Neumann
classification of projections (in a von Neumann algebra) could be extended to these
more general $C^*$-algebras \cite{Kaplansky1951, Kaplansky1953}.

Recall that a unital $C^*$-algebra $\cA$ is an $AW^*$-algebra if

(i) each maximal abelian $*$-subalgebra is norm-closure the span of all  its projections;

(ii) each family of orthogonal projections has a least upper bound in $P(\cA).$

One of the most convenient characterisation is the following \cite{Saito-Wright}:

{\it An $AW^*$-algebra is a unital $C^*$-algebra in which each maximal abelian *-subalgebra is monotone complete.}

 By \cite[Proposition II.18]{Akemann69}, any projection $e$ in an $AW^*$-algebra $\cA$ is open and closed.

Let $\cA$ be an arbitrary $C^*$-algebra. Recall that $\cA_{sa}$ is a partially ordered
real Banach space with positive cone $\{x^* x : x \in \cA\}.$
If each upper bounded monotone increasing net (respectively, sequence) in $\cA_{sa}$
has a least upper bound in $\cA$,
 then $\cA$ is said to be monotone 
complete  (respectively, $\sigma$-complete) .

A subset $A$ of $\cA_{sa}$ is said to be order-dense in $\cA_{sa}$
if, whenever $a \in  \cA_{sa}$, $a$ is the supremum of $\{x \in  A : x\le a\}$ and $a$ is the infimum of $\{y \in  A : y\ge a\},$  with respect to the partial ordering of $\cA_{sa}$.

Recall \cite{Wright1976, Wright1976-1} that a $C^*$-algebra $\cA$ is said to be a {\it Kaplansky--Rickart algebra}
if

(i) $\cA$  is monotone $\sigma$-complete;

(ii) there exists an  order-dense countable  subset of $\cA_{sa}.$

It is known that each Kaplansky--Rickart algebra is a monotone complete
$\sigma$-finite $AW^*$-algebra. Any  separable $C^*$-algebra can be embedded as an order-dense subset of some Kaplansky--Rickart algebra (see \cite[Theorem 4.3]{Wright1976}).

\begin{theorem}\label{bcpaw}
Let $\cA$ be an $AW^*$-algebra without summand of type II$_1$. Then $\cA$ has the BCP/UBCP if and only if it is a Kaplansky--Rickart algebra.
\end{theorem}

\begin{proof} $(\Rightarrow):$ Let $\cA$ be an $AW^*$-algebra having the BCP.
Take a separable $C^*$-subalgebra $\cB$ in $\cA$ with the condition  (c) of Theorem~\ref{main-thm}  and  a norm dense countable subset $B$ in $\cB_{sa}$ such that $\mathbf{1}\in B$. Let us show that $B$ is an  order-dense subset in $\cA_{sa}.$

Take an arbitrary non-zero projection $e$ in $\cA.$
By \cite[Proposition II.18]{Akemann69}, the projection 
$e$ is simultaneously open and closed in $\cA^{**}$.
By Theorem~\ref{main-thm} (condition (f)), the projection $e$ contains a dense  open subprojection $f$ from $\cB^{**}$. Assume  $e-f$ is nonzero.
Since $\cA$ is an $AW^*$-algebra, we have $e-f \in \cA$. Again, by \cite[Proposition II.18]{Akemann69}, $e-f$ is an open projection in $\cA^{**}$. By Theorem~\ref{main-thm}~(e),
 there exists
a nonzero open projection $e'$ in $\cB^{**}$ such that $e'\le e-f$,
contradicting the density of $f$ in $e$.  Hence,
$e=f$ is an open projection in $\cB^{**}$.
Since $\mathbf{1}-e \in \cA$, it follows that ${\bf 1}-e $ is also an open projection in $\cB^{**}$. Hence, $e$ is an open and a closed projection 
in $\cB^{**}$. Hence, by the definitions of open and closed projections, we have 
\begin{align}\label{esupB}
e=\sup\left\{x\in \cB_{sa}: x\le e\right\}=\inf\left\{y\in \cB_{sa}: y\ge e\right\}.
\end{align}
Since $B$ is norm-dense in $\cB_{sa}$, 
we may replace $\cB_{sa}$ with $B$
  in \eqref{esupB},   that is,\footnote{Indeed, 
for any $x\in \cB_{sa}$ and $n\ge 1$, there exist $x_n, y_n\in B$ such that
$\left\|\left(x-\frac{1}{n}\mathbf{1}\right)-x_n\right\|_\infty \le \frac{1}{n}$ and
$\left\|y_n-\left(x+\frac{1}{n}\mathbf{1}\right)\right\|_\infty \le \frac{1}{n}$. Thus, 
$0\le x-x_n\le \frac{2}{n}\mathbf{1}$ and 
$0\le y_n-x\le \frac{2}{n}\mathbf{1}$, which allows us to change $\cB_{sa}$ with $B$.}
\begin{align}\label{esup}
e=\sup\left\{x\in B: x\le e\right\}=\inf\left\{y\in B: y\ge e\right\}.
\end{align}

Let  $a=\sum\limits_{k=1}^n \lambda_k e_k$ be a simple element in $\cA_{sa}$. Applying~\eqref{esup} to  each $e_k$ ($k=1,\ldots, n$), we obtain
\begin{align*}
\sup\{x\in B: x\le  a\}=a,\,\,\,\inf\{x\in B: x\ge  a\}=a.
\end{align*}

Now, take an arbitrary self-adjoint element  $a\in \cA_{sa}$.
Using a spectral resolution $a=\int\limits_{-\infty}^{\infty}\lambda de_\lambda$ of the element $a,$ we can find a sequence $\{a_n\}_{n\ge1}$ of increasing  simple elements in $\cA_{sa}$ such that
$\sup\limits_{n\ge 1}a_n=a.$ As we have shown above,  for any $n$,  there exists  a sequence $\{b_{n,m}\}_{m\ge 1}\subset B$ such that $\sup\limits_{m\ge 1}b_{n,m}=a_n.$
Then
$$
a\ge \sup\{x \in  B : x\le a\}\ge \sup\limits_{n,m\ge 1} b_{n,m}\ge \sup\limits_{n\ge 1} a_n =a.
$$
Hence, we obtain that
any $a \in  \cA_{sa}$ is the supremum of $\{x \in  B : x\le a\}$ and, arguing similarly,  $a$ is the infimum of $\{y \in  B : y\ge a\}.$

Since $\cA$ is an $AW^*$-algebra without type II$_1$ summands,  it is monotone $\sigma$-complete by \cite[Theorem]{CP84}. Hence, $\cA$ is a Kaplansky--Rickart algebra.

 $(\Leftarrow):$
Let $\cA$ be a Kaplansky--Rickart algebra. By \cite[Proposition A]{Wright1976-1}, the space $P(\cA)$ of all pure states on $\cA$ has a countable $\pi$-base. Therefore
 by Theorem~\ref{bcptopcr}, $\cA$ has the BCP/UBCP.
The proof is complete.
\end{proof}

\begin{remark}
Let $\cA$ be an infinite-dimensional $AW^*$-algebra. Then, $\cA$ contains an infinite-dimensional abelian $AW^*$-subalgebras, 
in particular, 
it 
contains a copy of $\ell_\infty$.{\color{blue}\footnote{Indeed, if $\cZ$ is an infinite-dimensional abelian $AW^*$-algebra, then
$\cZ\cong C(T)$, where $T$ is an infinite extremally disconnected compact Hausdorff space (see \cite[Chapter 1, \S7, Theorem~1]{Berber}). Since
$T$ is infinite, it follows that it contains a countable family of disjoint nonempty clopen subsets. 
The set of all characteristic functions of these subsets corresponds to a countable family of mutually orthogonal nonzero projections in
$\cZ$. Hence, $\cZ$ contains a $^*$-subalgebra, which is  $^*$-isomorphic to $\ell_\infty$.}} Hence, $\cA$ is not norm separable.
In particular, every infinite-dimensional Kaplansky--Rickart algebra is a non-separable Banach space having the BCP/UBCP.
\end{remark}

We will end this paper with 
  several concrete examples of atomless $AW^*$-algebras having the BCP, which are  in contrast with the case of von Neumann algebras~\cite{HKL2023}.

{\bf 1.} The first example is the so-called Dixmier algebra (see \cite[Page 99]{AK}, \cite{Wright1976}).

Let $\nabla$ be the complete Boolean algebra of all regular open subsets of the interval
$[0, 1]$ and let  $K=S(\nabla)$ be the Stone extremal completely disconnected compactum associated with $\nabla.$
Then $\cD=C(K)$ is an atomless  abelian  $AW^*$-algebra
such that the Boolean algebra of projections ($\cong\nabla$) of $\cD$ is    countably generated.
It is then a consequence
of \cite[Theorem 4.3]{Wright1976} that $\cD$ is a Kaplansky--Rickart algebra. Hence, by Theorem~\ref{bcpaw},
$\cD$ has the BCP/UBCP.

In general, any commutative Kaplansky--Rickart algebra is a direct sum of the following algebras \cite[Corollaty G]{Wright1976-1}.
\begin{itemize}
\item the Dixmier algebra $\cD;$ $\ell_\infty$ and the space $c_n$ of $n$-dimensional vector space equipped with the supremum norm, where $n\in \mathbb{N}.$
\end{itemize}
All of above spaces have the BCP.

{\bf 2.} Let $\cA$ be an $AW^*$-algebra of type I$_n,$  where $n\in \mathbb{N}\cup\{\aleph_0\},$ with center $\cD,$  that is, there exists a system of faithful pairwise orthogonal abelian
projections $\{e_i\}_{i\in I}$ of cardinality $n.$ Then, $\cA$ is a Kaplansky--Rickart algebra \cite[Corollaty F]{Wright1976-1} and hence has the BCP/UBCP.

{\bf 3.} Let $\cM $ be a wild $AW^*$-factor of type III (in particular, atomless)  which
is not a von Neumann algebra (see \cite{Wright1976-1} for the definition). Then  $\cM$ is a Kaplansky--Rickart algebra (see \cite[Theorem N]{Wright1976-1}), and hance,
$\cM$ has the BCP.

In \cite[Theorem 3.1]{HKL2023}, it was shown that a von Neumann algebra
$\cM$ possesses the BCP/UBCP if and only if it can be expressed as a finite or countable direct sum of algebras of the form
$B(H)$, where $H$ is a separable Hilbert space.

$$\\$$

{\bf Conflict of interest:} On behalf of all authors, the corresponding author states
that there is no conflict of interest.

{\bf Data availability:} Not applicable.

\end{document}